\documentclass{amsart}

\usepackage{amssymb,amstext,amsmath,amscd,amsthm,amsfonts,enumerate,graphicx,latexsym,stmaryrd,enumitem}
\newtheorem{thm}{Theorem}[section]
\newtheorem{lem}[thm]{Lemma}
\newtheorem{prop}[thm]{Proposition}
\newtheorem{cor}[thm]{Corollary}
\theoremstyle{definition}
\newtheorem{dfn}[thm]{Definition}

\newtheorem{ex}[thm]{Example}

\newtheorem*{thmA}{Theorem \ref{thmA}}
\newtheorem*{thmB}{Theorem \ref{thmB}}
\theoremstyle{remark}

\newtheorem*{claim*}{Claim}

\numberwithin{equation}{thm}

\def\grade{\operatorname{\mathsf{grade}}}

\def\pd{\operatorname{\mathsf{pd}}}

\def\ge{\geqslant}

\def\le{\leqslant}

\def\Res{\operatorname{Res}}

\author{Yukio Nakamura}
\address[Yukio Nakamura]{1-1-1 Higashi-Mita, Tama-ku, Kawasaki-shi, Kanagawa 214-8571, Japan}
\email{y \_nakamu@meiji.ac.jp}

\author{Kaori Shimada}
\address[Kaori Shimada]{1-1-1 Higashi-Mita, Tama-ku, Kawasaki-shi, Kanagawa 214-8571, Japan}
\email{k \_shimada@meiji.ac.jp}

\author{Kouki Yoshida}
\address[Kouki Yoshida]{1-1-1 Higashi-Mita, Tama-ku, Kawasaki-shi, Kanagawa 214-8571, Japan}
\email{}


\begin{document}
\baselineskip 12.44pt
\allowdisplaybreaks
\title[Hilbert Coefficients of CM Graded Modules with Pure Resolutions]{Hilbert Coefficients of Cohen--Macaulay Graded Modules with Pure Resolutions}


\begin{abstract}
We extend the Huneke--Miller theorem, which gives the multiplicity of a Cohen--Macaulay graded module $M$ with a pure resolution, to results concerning general Hilbert coefficients $e_i(M)$. Subsequently, by applying Boij--S\"{o}derberg theory, we determine the possible ranges for $e_1(M)$ and $e_2(M)$.
\end{abstract}
\maketitle



\section{Introduction}

Let $R$ be the polynomial ring over a field $K$, and let $M$ be a finitely generated graded $R$-module of dimension $d$.
The Hilbert polynomial of $M$ is a polynomial with rational coefficients of the form:
\[
	P_M(X) = \sum_{i=0}^{d-1} (-1)^i e_i(M)\dbinom{X+d-1-i}{d-1-i},
\]
where  $\ell_K(M_n) = P_M(n)$ is satisfied for all sufficiently large $n \in \mathbb{Z}$ and each coefficient $e_i(M)$ is an integer, where let $\ell_K(-)$ denote the length of a $K$-vector space.
The coefficient $e_i(M)$ is called the $i$-th Hilbert coefficient and is uniquely determined by $M$.
While the multiplicity of $M$, $e_0(M)$, has been extensively studied for a long time, the study of the coefficients $e_1(G(I))$, $e_2(G(I))$ for the associated graded ring $G(I)$ of an ideal $I$ over a local ring is also recognized as important.
Recently, Nishida has developed a method for calculating the general Hilbert coefficients $e_i(M)$ \cite{N}.

The purpose of this paper is to determine each Hilbert coefficient $e_i(M)$ for a Cohen--Macaulay module $M$ with a pure resolution.
As a previous result, the following well-known  result by Huneke and Miller is recalled \cite{HM}.
Let $I$ be a homogeneous ideal of $R$. Suppose that $R/I$ is Cohen--Macaulay and $R/I$ has the following pure resolution: 
\[
	0 \to R(-d_p)^{\beta_p} \to \cdots \to R(-d_2)^{\beta_2} \to R(-d_1)^{\beta_1} \to R \to R/I \to 0.
\]
Then 
\[
	e_0(R/I) = \frac{d_1d_2\cdots d_p}{p!}.
\]
This result motivated the multiplicity conjecture proposed by Huneke and Srinivasan \cite{HS}, which will be discussed later.

In this paper, a certain $n$-variable polynomial $\tau_n(x_1,\ldots,x_n)$ defined via the symmetric group $\frak{S}_n$ plays an important role (see Definition \ref{delta}).
In terms of $\tau_n(x_1,\ldots,x_n)$, our main theorem can be stated as follows:

\begin{thmA}
Let $M$ be a Cohen--Macaulay $R$-module, which is minimally generated by $\beta$-elements and let $i$ be a non-negative integer.
Suppose that $M$ has the pure resolution of type $d = (d_0,\cdots,d_p)$. Then, $i$-th Hilbert coefficient of $M$ is given by
\[
	e_i(M) = \frac{\beta\prod_{j=1}^{p}\left(d_j-d_0\right)}{(p+i)! i!}\tau_i(\delta^d_{i,1},\dots,\delta^d_{i,i}),
\]
where $\delta^d_{i,n}=\sum_{j=0}^p d_j^n-\sum_{j=0}^{p+i-1}j^n$.
\end{thmA}

By definition, it follows that $\tau_0 = 1$, so this is consistent with the result of Huneke-Miller. \medskip

The multiplicity conjecture proposed by Huneke and Srinivasan states that if $R/I$ has a graded minimal free resolution of the form
\[
0 \to \bigoplus_j R(-j)^{\beta_{pj}} \to \cdots \to \bigoplus_j R(-j)^{\beta_{0j}} \to R/I \to 0,
\]
and we define $\underline{d}_i = \min \{ j \mid \beta_{ij} \ne 0 \}$ and $\overline{d}_i = \max \{ j \mid \beta_{ij} \ne 0 \}$ , then
\[
	\frac{\underline{d}_1 \cdots \underline{d}_p}{p!} \le e_0\left(R/I\right) \le \frac{\overline{d}_1 \cdots \overline{d}_p}{p!}.
\]
This conjecture was affirmatively solved by Eisenbud and Schreyer \cite{ES} using Boij--S\"{o}derberg theory \cite{BS}.
By applying Boij-S\"{o}derberg theory, we investigate the range of $e_1(M)$ and $e_2(M)$, and obtain the following results.

\begin{thmB}
Let $M$ be a Cohen--Macaulay $R$-module of codimension $p$. If $\underline{d}_0 = \overline{d}_0\ge 0$, then the following inequalities hold:
\begin{align*}
	\frac{\prod_{k=1}^p(\underline{d}_k-\underline{d}_0)}{(p+1)!}\sum_{j=0}^p\left(\underline{d}_j-j\right) \le & \frac{e_1(M)}{\mu(M)} \le \frac{\prod_{k=1}^p(\overline{d}_k-\overline{d}_0)}{(p+1)!}\sum_{j=0}^p\left(\overline{d}_j-j\right), \\
	\frac{\prod_{k=1}^p(\underline{d}_k-\underline{d}_0)}{(p+2)! 2!}\tau_2\left(\delta^{\underline{d}}_{2,1},\delta^{\underline{d}}_{2,2}\right) \le & \frac{e_2(M)}{\mu(M)} \le \frac{\prod_{k=1}^p(\overline{d}_k-\overline{d}_0)}{(p+2)! 2!}\tau_2\left(\delta^{\overline{d}}_{2,1},\delta^{\overline{d}}_{2,2}\right),
\end{align*}
where $\mu(M)$ denotes the number of minimal generators of $M$.
\end{thmB}

The structure of this paper is as follows. In Section~2, we recall basic definitions and properties concerning Hilbert series, Hilbert polynomials, Hilbert coefficients, and pure resolutions, and express the Hilbert coefficients of a module with a pure resolution in terms of derivatives of its $S$-polynomial. In Section~3, we prove our first main result (Theorem~\ref{thmA}) using the residue theorem, recurrence relations, and a generating function for the polynomials $\tau_n$, and we also compute the Hilbert coefficients of modules with an $m$-linear resolution (Theorem~\ref{thmB}). Finally, in Section~4, we apply Boij--S\"{o}derberg theory and the monotonicity of $\tau_2$ to establish the bounds for $e_1(M)/\mu(M)$ and $e_2(M)/\mu(M)$ (Theorem~\ref{e_i_bounds}).

\section{Preliminary}
Let $R = K[x_1,\ldots,x_n]$ be the polynomial ring in $n$ variables over a field $K$. We consider $R$ as a graded ring by assigning degree one to each $x_i$. All $R$-modules in this article are assumed to be finitely generated and graded. The $s$-th twist of an $R$-module $M$, denoted by $M(s)$, is defined by $M(s)_i = M_{i+s}$. For an $R$-module $M$ of dimension $d$, its Hilbert series $H_M(t) = \sum_n \ell_K(M_n)t^n$ can be uniquely expressed as a rational function $H_M(t) = Q_M(t)/(1-t)^d$ by the Hilbert-Serre theorem. Here, $Q_M(t) \in \mathbb{Z}[t,t^{-1}]$ is a Laurent polynomial whose coefficients constitute the $h$-vector of $M$. By expanding the numerator polynomial $Q_M(t)$ into a Taylor series around $t=1$ and extracting the coefficient of $t^X$ for sufficiently large $X \gg 0$ via the negative binomial theorem, the Hilbert polynomial is generally given by
\[
	P_M(X) = \sum_{i=0}^{d-1} (-1)^i \frac{Q_M^{(i)}(1)}{i!} \binom{X+d-1-i}{d-1-i}.
\]
Hence, by comparing the coefficients, the Hilbert coefficients $e_i(M)$ can be expressed in terms of the polynomial $Q_M(t)$ as follows:
\[
	e_i(M) = \frac{Q_M^{(i)}(1)}{i!}.
\]

If the $R$-module $M$ has a minimal free resolution given by
\[
	0\to \bigoplus_j R(-j)^{\beta_{pj}}\to\cdots\to \bigoplus_jR(-j)^{\beta_{0j}}\to M\to 0.
\]
The integers $\beta_{ij}(M) = \beta_{ij}$ are the graded Betti numbers of $M$, and the matrix $\beta(M) = \left(\beta_{ij}\right)$ is called the {\it Betti diagram} of $M$. In this setting, it is known that the Hilbert series of $M$ is given by $H_M(t) = S_M(t)/(1-t)^n$, where $S_M(t)$ is the S-polynomial of $M$ defined by $S_M(t) = \sum_{i,j}(-1)^i\beta_{ij}t^j$. If $M$ is a Cohen--Macaulay $R$-module, it follows that $n-d = \pd M = p$. Thus, $Q_M(t)$ is given by:
\[
	Q_M(t) = \frac{S_M(t)}{(1-t)^p}.
\]

The fact that $S_M(t)$ is divisible by $(1-t)^p$ is equivalent to $S^{(i)}_M(1) = 0$ for $i = 0,1,\dots,p-1$. This leads to the following system of linear equations:
\[(\ast) ~ \begin{cases}
	\sum_{i,j}(-1)^i \beta_{ij} & = 0, \\
	\sum_{i,j}(-1)^i j\beta_{ij} & = 0, \\
	& \vdots \\
	\sum_{i,j}(-1)^i j^{p-1}\beta_{ij} & = 0.
\end{cases}\]

For any non-negative integer $i$, applying the Leibniz rule to $S_M(t) = Q_M(t)(1-t)^p$, we obtain:
\[
	S_M^{(p+i)}(t) = \frac{d^{p+i}}{dt^{p+i}}\left(Q_M(t)(1-t)^p\right) = \sum_{k=0}^p\binom{p+i}{k}\left((-1)^k\frac{p!(1-t)^{p-k}}{(p-k)!}\right)Q_M^{(p+i-k)}(t).
\]
Consequently, the following relation holds:
\[
	S_M^{(p+i)}(1) = (-1)^p(p+i)!\frac{Q_M^{(i)}(1)}{i!} = (-1)^p(p+i)!e_i(M).
\]

\begin{dfn}
We say that an $R$-module $M$ has a {\it pure resolution} of type $d=\left(d_0,d_1,\ldots,d_p\right)$ if its minimal free resolution is of the form
\[
	0 \to R(-d_p)^{\beta_p} \to\cdots \to R(-d_0)^{\beta_0} \to M \to 0.
\]
\end{dfn}

Let $M$ be a Cohen--Macaulay $R$-module with a pure resolution of type $d = (d_0, d_1, \dots, d_p)$. In this case, the S-polynomial of $M$, $S_M(t)$ is given by $\sum_j (-1)^j \beta_j t^{d_j}$. For any non-negative integer $i$, the $(p+i)$-th derivative of $S_M(t)$ is
\[
	S_M^{(p+i)}(t) = \sum_{j=0}^p(-1)^j \frac{d_j!}{(d_j - (p+i))!} \beta_j t^{d_j-p-i}.
\]
As established above, the $i$-th Hilbert coefficient $e_i(M)$ is related to the S-polynomial by $e_i(M) = (-1)^p \frac{1}{(p+i)!} S_M^{(p+i)}(1)$. Consequently, we obtain the following explicit formula:
\begin{align*}
	e_i(M) & = (-1)^p \frac{1}{(p+i)!} \sum_{j=0}^p (-1)^j \frac{d_j!}{\left(d_j - (p+i)\right)!} \beta_j \\
	& = (-1)^p \sum_{j=0}^p (-1)^j \frac{d_j!}{(p+i)! \left(d_j - (p+i)\right)!} \beta_j = \sum_{j=0}^p (-1)^{p+j} \beta_j \binom{d_j}{p+i}.
\end{align*}

\section{Main theorem}
In this section, we present several results concerning the calculation of Hilbert coefficients for a Cohen--Macaulay module $M$ with a pure resolution. We begin by recalling a known result regarding the Betti numbers of such a module.

For details of the following theorem, see Herzog and K\"{u}hl \cite{HK}, Boij and S\"{o}derberg \cite{BS}, and Migliore, Nagel, and R\"{o}mer \cite{MNR}.

\begin{thm}\label{HK}
Suppose that a Cohen--Macaulay $R$-module $M$ has a pure resolution of type $d=\left(d_0,d_1,\ldots,d_p\right)$, then, for each $1 \le i \le p$, the Betti numbers $\beta_i$ are given by
\[
	\beta_i = (-1)^{i+1}\beta_0\prod_{\substack{k=1 \\ k \neq i}}^p\frac{d_k-d_0}{d_k-d_i}.
\]
\end{thm}

Our objective is to apply this theorem to express the Hilbert coefficients of a Cohen--Macaulay $R$-module $M$ with a pure resolution in terms of $\beta_0$ and the sequence $(d_0, \ldots, d_p)$.

Before proceeding to our main results, we briefly review the relevant properties and concepts of residues of rational functions.

If a complex function $f(z)$ has a Laurent expansion $\sum_{n = -\infty}^{\infty} a_n(z-c)^n$ at an isolated singularity $z=c$, the coefficient $a_{-1}$ is called the {\it residue} of $f(z)$ at $c$, denoted by $\Res_c f(z)$. This concept plays a central role in complex analysis; specifically, the {\it Residue Theorem} states that if $f(z)$ is holomorphic on and inside a simple closed curve $C$ except for a finite number of isolated singularities $c_1,\ldots, c_n$ inside $C$, the integral along $C$ is given by $2\pi i \sum_{k=1}^n \Res_{c_k} f(z)$.

In the particular case where $z=c$ is a simple pole of $f(z)$, the residue is computed as $\lim_{z \to c} (z-c) f(z)$. Furthermore, if $f(z)$ is a rational function, singularities may occur not only in the complex plane but also at the point at infinity, $z = \infty$. The sum of all these residues satisfies the {\it residue sum formula}:
\[
	\sum_{i=1}^n \Res_{c_i} f(z) + \Res_{\infty} f(z) = 0.
\]
The residue at infinity can be calculated via the change of variables $z\mapsto 1/z$ as $-\Res_{0} \left(z^{-2}f\left(z^{-1}\right)\right)$.

\begin{lem}\label{lemA}
Suppose $M$ is a Cohen--Macaulay module with a pure resolution of type $(d_0,\ldots,d_p)$. Then, for any non-negative integer $i$, the $i$-th Hilbert coefficient is given by
\[
	e_i(M) = \beta_0\frac{\prod_{j=1}^p\left(d_j-d_0\right)}{(p+i)!}\cdot \frac{\alpha^{(i)}(0)}{i!},
\]
where
\[
	\alpha(z) = \frac{\prod_{k=0}^{p+i-1}(1-kz)}{\prod_{k=0}^{p}(1-d_kz)}.
\]
\end{lem}
\begin{proof}
As previously established, $e_i(M) = (-1)^{p}\sum_{j=0}^{p}(-1)^{j}\beta_{j} \binom{d_j}{p+i}$. Furthermore, according to Theorem \ref{HK}, $\beta_j$ is given by:
\[
	\beta_j =(-1)^{j+1}\beta_0\prod_{\substack{k\neq 0 \\ k \neq j}} \frac{d_k-d_0}{d_k-d_j}
\]
Substituting these into the expression for $e_i(M)$, we have:
\begin{align*}
e_i(M) &= (-1)^{p}\sum_{j=0}^p(-1)^{2j+1}\beta_0\prod_{\substack{k \neq 0 \\ k \neq j}}\frac{d_k-d_0}{d_k-d_j} \binom{d_j}{p+i} \\
	&= (-1)^{p+1}\beta_0\sum_{j=0}^p(-1)^{p-1}\prod_{\substack{k \neq 0 \\ k \neq j}}\frac{d_k-d_0}{d_j-d_k} \binom{d_j}{p+i} \\
	& = \beta_0\sum_{j=0}^p \frac{\prod_{k=1}^p\left(d_k-d_0\right)}{\prod_{k \neq j}\left(d_j-d_k\right)}\cdot\frac{d_j(d_j-1) \cdots (d_j-i-p+1)}{(p+i)!} \\
	& = \beta_0\frac{\prod_{k=1}^p\left(d_k-d_0\right)}{(p+i)!} \cdot\sum_{j=0}^p \frac{\prod_{k=0}^{p+i-1}(d_j-k)}{\prod_{k \neq j}\left(d_j-d_k\right)}.
\end{align*}
Let $f(z)$ be the rational function defined by $f(z) = \displaystyle \frac{\prod_{k=0}^{p+i-1}(z-k)}{\prod_{k=0}^{p}(z-d_k)}$. Letting $g_j(z) = (z-d_j)f(z)$, we have $g_j(z) = \displaystyle \frac{\prod_{k=0}^{p+i-1}(z - k)}{\prod_{k\neq j}(z-d_k)}$. Since $z = d_0,d_1,\ldots,d_p$ are simple poles of $f(z)$, the residue of $f(z)$ at each $d_j$ is given by:
\[
	\Res_{d_j}f(z) = \lim_{z \to d_j}(z-d_j) f(z) = g_j(d_j).
\]
Moreover, by the residue theorem, the sum $\sum_{j=0}^p g_j(d_j)$ can be calculated as:
\begin{eqnarray*}
	\sum_{j=0}^{p}\Res_{d_j}f(z) & = & \Res_0\left(z^{-2}f\left(z^{-1}\right)\right) \\
	& = & \Res_0\left(\frac{\prod_{k=0}^{p+i-1}(\frac{1}{z}-k)}{\prod_{k=0}^{p}(\frac{1}{z}-d_{k})} \cdot \frac{1}{z^{2}} \right) \\
	& = & \Res_0\left(\frac{\prod_{k=0}^{p+i-1}(1-kz)}{\prod_{k=0}^p(1-d_kz)} \cdot \frac{1}{z^{i+1}}\right).
\end{eqnarray*}
By defining $\alpha(z) = \displaystyle \frac{\prod_{k=0}^{p+i-1}(1-kz)}{\prod_{k=0}^{p}(1-d_kz)}$, we expand $\alpha(z)$ into Maclaurin series:
\[
	\alpha(z) = \sum_{\ell=0}^{\infty}\frac{\alpha^{(\ell)}(0)}{\ell!}z^{\ell}.
\]
Thus, the Laurent expansion of $\dfrac{\alpha(z)}{z^{i+1}}$ is given by:
\[
	\frac{\alpha(z)}{z^{i+1}} = \sum_{\ell=0}^{\infty}\frac{\alpha^{(\ell)}(0)}{\ell!} z^{\ell-i-1}.
\]
This implies that $\Res_0\left(\dfrac{\alpha(z)}{z^{i+1}}\right) = \dfrac{\alpha^{(i)}(0)}{i!}$. Consequently, we obtain $e_i(M) = \beta_0\dfrac{\prod_{j=1}^{p}\left(d_j-d_0\right)}{(p+i)!} \cdot \dfrac{\alpha^{(i)}(0)}{i!}$.
\end{proof}

In the following, we aim to provide a more detailed description of the rational function $\alpha(z)$. To this end, we introduce the value $\delta^d_{i,n}$ associated with a strictly increasing sequence $d = (d_0, \ldots, d_p)$.

\begin{dfn}\label{delta}
For a strictly increasing sequence of integers $d = (d_0, \ldots, d_p)$, and non-negative integers $i$ and $n$, we define
\[
	\delta^d_{i,n} = \sum_{j=0}^p d_j^n - \sum_{j=0}^{p+i-1} j^n.
\]
When there is no risk of confusion, we simply denote $\delta^d_{i,n}$ by $\delta_{i,n}$.
\end{dfn}

\begin{lem}\label{lemB}
Under the assumption of Lemma \ref{lemA}, the following recurrence relation for $\alpha^{(n)}(0)$ holds in terms of $\delta^d_{i,n}=\delta_{i,n}$:
\[
	\alpha^{(n)}(0) = \sum_{k=0}^{n-1}\frac{(n-1)!}{k!}\alpha^{(k)}(0)\delta_{i,n-k}.
\]
\end{lem}
\begin{proof}
Taking the natural logarithm of both sides of $\alpha(z) = \dfrac{\prod_{j=0}^{p+i-1}(1-jz)}{\prod_{j=0}^{p}(1-d_jz)}$ and differentiating with respect to $z$, we obtain
\[
	\alpha^{(1)}(z) = \left(\sum_{j=0}^p\frac{d_j}{1-d_jz} - \sum_{j=0}^{p+i-1}\frac{j}{1-jz}\right)\cdot \alpha(z).
\]
By setting
\[
	\beta(z) = \sum_{j=0}^p\frac{d_j}{1-d_jz}-\sum_{j=0}^{p+i-1}\frac{j}{1-jz},
\]
we have
\[
	\alpha^{(n)}(0) = \left(\alpha\beta\right)^{(n-1)}(0) =\sum_{k=0}^{n-1}\binom{n-1}{k}\alpha^{(k)}(0)\beta^{(n-1-k)}(0).
\]
Furthermore, since $\beta^{(n)}(0) = n! \left( \sum_{j=0}^pd_j^{n+1}-\sum_{j=0}^{p+i-1}j^{n+1}\right)$, it follows that
\begin{eqnarray*}
	\alpha^{(n)}(0) & = & \sum_{k=0}^{n-1}\frac{(n-1)!}{k! (n-1-k)!}\cdot \alpha^{(k)}(0) \cdot (n-1-k)! \left( \sum_{j=0}^pd_j^{n-k}-\sum_{j=0}^{p+i-1}j^{n-k}\right) \\
	& = & \sum_{k=0}^{n-1}\frac{(n-1)!}{k!}\alpha^{(k)}(0)\delta_{i,n-k}.
\end{eqnarray*}
\end{proof}

To provide a more explicit characterization of $\alpha(z)$, we define a polynomial $\tau_n$ in $n$ variables.

\begin{dfn}
Let $x_1,\ldots,x_n$ be variables. We define the polynomial $\tau_n(x_1,\ldots,x_n)$ associated with the symmetric group $\mathfrak{S}_n$ by 
\[
	\tau_n(x_1,\ldots,x_n) = \sum_C y_C x_C.
\]
Here, $C$ runs over all conjugacy classes of $\mathfrak{S}_n$, and $y_C$ denotes the number of permutations belonging to $C$. For a permutation in $\mathfrak{S}_n$, we denote its cycle type by $(i_1,i_2,\ldots,i_n)$ if it contains $i_k$ cycles of length $k$ for each $k = 1,\ldots,n$. If $C$ consists of the permutations of cycle type $(i_1,\ldots,i_n)$, we set $x_C = x_1^{i_1}\cdots x_n^{i_n}$. By convention, we set $\tau_0 = 1$.
\end{dfn}

\begin{ex}\label{tau_ex}
For $n = 1, 2, 3, 4$, the polynomials $\tau_1, \tau_2, \tau_3$, and $\tau_4$ are given as follows.
\begin{eqnarray*}
	& &\tau_1(x_1) = x_1 \\
	& &\tau_2(x_1,x_2) = x_1^2+x_2 \\
	& &\tau_3 (x_1,x_2,x_3) = x_1^3+3x_1x_2+2x_3\\
	& &\tau_4(x_1,x_2,x_3,x_4) = x_1^4+6x_1^2x_2+8x_1x_3+3x_2^2+6x_4
\end{eqnarray*}
\end{ex}

The following lemma may be a well-known fact; however, for the sake of completeness, we provide its statement along with the proof.

\begin{lem}\label{lemC}
Let $C$ be the conjugacy class of $\mathfrak{S}_{n}$ consisting of permutations with cycle type $(i_1,i_2,\ldots,i_n)$. Then the following holds:
\[
	y_C = \frac{n!}{\prod_{k=1}^nk^{i_k} i_k!}.
\]
\end{lem}
\begin{proof}
For a permutation $\sigma \in \mathfrak{S}_{n}$, we represent $\sigma$ as a product of disjoint cycles:
\[
	\sigma = (a_{11} \; a_{12} \; \cdots \; a_{1\ell_1})\cdots (a_{s1}\; a_{s2}\; \cdots \; a_{s\ell_s})
\]
where $\ell_1+\cdots+\ell_s = n$. The total number of ways to arrange the integers from $1$ to $n$ into $a_{11}$ through $a_{s\ell_s}$ is $n!$. Suppose that the cycle type of $\sigma$ is $(i_1,\ldots,i_n)$. If we focus on a cycle of length $k$, there are $k$ equivalent representations for the same cycle due to cyclic shifts. Since there are $i_k$ such cycles of length $k$, this accounts for a redundancy of $k^{i_k}$. Furthermore, since the product of disjoint cycles is commutative, changing the order of these $i_k$ cycles does not alter the permutation. This introduces an additional $i_k!$ ways to arrange the same cycles. Consequently, for each cycle length $k$, there are a total of $k^{i_k}i_k!$ redundant representations. Considering this for all $1 \le k \le n$, the total number of distinct permutations with this cycle type, denoted by $y_C$, is given by:
\[
	y_C = \frac{n!}{\left(n^{i_n} i_n!\right)\cdots\left(k^{i_k} i_k!\right)\cdots\left(1^{i_1} i_1!\right)}.
\]
\end{proof}

\begin{lem}\label{lemD}
Let $x_1,\ldots,x_n$ be variables. The following equation holds for the generating function $\displaystyle\sum_{n=0}^\infty\frac{\tau_n(x_1,\ldots,x_n)}{n!}t^n$:
\[
	\sum_{n=0}^{\infty}\frac{\tau_n(x_1,\ldots,x_n)}{n!}t^n = \exp\left(\sum_{k=1}^{\infty}\frac{x_k}{k}t^k\right).
\]
\end{lem}
\begin{proof}
For $n\geq1$, we compare the coefficients of $t^n$ on both sides. Lemma \ref{lemC} yields
\[
	\frac{\tau_n(x_1,\ldots,x_n)}{n!} = \sum_{(i_1,\dots ,i_n)} \frac{1}{\prod_{k=1}^nk^{i_k}i_k!} x_1^{i_1}\cdots x_n^{i_n} = \sum_{\sum ki_k = n} \left( \prod_{k=1}^n \frac{1}{i_k!} \left(\frac{x_k}{k}\right)^{i_k}\right).
\]
On the other hand, we have $\exp\left(\sum_{k=1}^{\infty}\frac{x_k}{k}t^k\right) = \sum_{j=0}^{\infty}\frac{1}{j!}\left(\sum_{k=1}^{\infty}\frac{x_k}{k}t^k\right)^j$. Let $\gamma_j$ be the coefficient of $t^n$ in $\frac{1}{j!}\left(\sum_{k=1}^{\infty}\frac{x_k}{k}t^k\right)^j$ for $1 \leq j \leq n$; then the coefficient of $t^n$ in $\exp\left(\sum_{k=1}^{\infty}\frac{x_k}{k}t^k\right)$ is given by $\sum_{j=1}^n\gamma _j$. Furthermore, the coefficient of $t^n$ in $\left(\sum_{k=1}^{\infty}\frac{x_k}{k}t^k\right)^j$ is the sum of
\[
	\frac{j!}{i_1!i_2!\cdots i_n!} \left(\frac{x_1}{1}\right)^{i_1} \left(\frac{x_2}{2}\right)^{i_2}\cdots \left(\frac{x_n}{n}\right)^{i_n}
\]
over all $(i_1,\ldots,i_n)$ satisfying $\sum_{k=1}^ni_k =j$ and $\sum_{k=1}^nki_k = n$. Consequently, since $\gamma_j = \sum_{\substack{\sum i_k = j \\ \sum ki_k = n}}\prod_{k=1}^n\dfrac{1}{i_k!}\left(\dfrac{x_k}{k}\right)^{i_k}$, the desired coefficient is
\[
	\sum_{j=1}^n\gamma_j = \sum_{\sum ki_k = n} \left(\prod_{k=1}^n \frac{1}{i_k!} \left(\frac{x_k}{k}\right)^{i_k}\right).
\]
This completes the proof.
\end{proof}

We are now ready to present the main result of this section.
\begin{thm}\label{thmA}
Suppose that $M$ is a Cohen--Macaulay module having a pure resolution of type $(d_0,\ldots,d_p)$. Then the following holds for any non-negative integer $i$:
\[
	e_i(M) = \beta_0\frac{\prod_{j=1}^{p}\left(d_j-d_0\right)}{(p+i)! i!}\tau_i(\delta_{i,1},\dots,\delta_{i,i}),
\]
where $\delta_{i,n} = \sum_{j=0}^p d_j^n - \sum_{j=0}^{p+i-1} j^n$.
\end{thm}
\begin{proof}
By Lemma \ref{lemA}, it suffices to show that $\alpha^{(n)}(0) = \tau_n(\delta_{i,1},\ldots,\delta_{i,n})$. To this end, we show that $\tau_n(\delta_{i,1},\ldots,\delta_{i,n})$ satisfies the recurrence relation given in Lemma \ref{lemB}.

According to Lemma \ref{lemD}, we have
\[
	\sum_{n=0}^{\infty}\frac{\tau_n(\delta_{i,1},\ldots,\delta_{i,n})}{n!}t^n = \exp\left(\sum_{k=1}^{\infty}\frac{\delta_{i,k}}{k}t^k\right).
\]In the remainder of this proof, we shall write $\tau_n(\delta_{i,1},\dots,\delta_{i,n})$ simply as $\tau_n$. Differentiating both sides of this equation with respect to $t$ yields
\[
	\sum_{n=1}^{\infty}\frac{\tau_n}{(n-1)!}t^{n-1} = \exp\left(\sum_{k=1}^{\infty}\frac{\delta_{i,k}}{k}t^k\right) \left(\sum_{k=1}^{\infty}\delta_{i,k}t^{k-1}\right) = \left(\sum_{k=0}^{\infty}\frac{\tau_k}{k!}t^{k}\right) \left(\sum_{k=1}^{\infty}\delta_{i,k}t^{k-1}\right).
\]
Comparing the coefficients of $t^{n-1}$ on both sides, we obtain
\[
	\frac{\tau_n}{(n-1)!} = \sum_{k=0}^{n-1}\frac{\tau_k}{k!} \delta_{i,n-k},
\]
which leads to the recurrence relation for $\tau_n$:
\[
	\tau_n = \sum_{k=0}^{n-1}\frac{(n-1)!}{k!}\tau_k\delta_{i,n-k}.
\]
Since $\tau_{0} = 1$ and $\alpha(0) = 1$, and since $\tau_n$ and $\alpha^{(n)}(0)$ satisfy the same recurrence relation and initial conditions, it follows by induction that $\alpha^{(n)}(0) = \tau_n$.
\end{proof}

Theorem \ref{thmA} recovers the following result by Huneke and Miller \cite{HM}.
\begin{cor}[Huneke--Miller]
Let $I$ be a homogeneous ideal of $R$. If $R/I$ is a Cohen--Macaulay ring having a pure resolution of type $(d_0,d_1,\ldots,d_p)$, then
\[
	e_0(R/I) = \frac{\prod_{j=1}^{p}d_{j}}{p!}.
\]
\end{cor}

\begin{proof}
Since $\beta_0 = 1$ and $d_0 = 0$, the claim follows immediately from Theorem \ref{thmA}.
\end{proof}

\begin{prop}\label{e_2}
Let $M$ be a Cohen--Macaulay module with a pure resolution of type $d=(d_0,\ldots,d_p)$ such that $d_0 \ge 0$. Then the following hold:
\begin{enumerate}
	\item $e_1(M) = 0$ if and only if $d_j = j$ for all $j=0,\ldots,p$.
	\item $e_2(M) = 0$ if and only if $d_p \le p+1$.
\end{enumerate}
\end{prop}

\begin{proof}
(i) By Theorem \ref{thmA}, $e_1(M) = 0$ if and only if $\tau_1(\delta_{1,1}) = 0$. Since $\tau_1(\delta_{1,1}) = \delta_{1,1} = \sum_{j=0}^p(d_j-j)$, it follows that $\tau_1(\delta_{1,1}) = 0$ if and only if $d_j=j$ for all $j = 0,\ldots,p$.

(ii) Similarly to the case of $e_1$, we have $e_2(M) = 0$ if and only if $\tau_2(\delta_{2,1},\delta_{2,2}) = 0$. Here, we establish the following claim:

\begin*{claim*} 
Let $d=(d_0,\ldots,d_p)$ and $d'=(d'_0,\ldots,d'_p)$ be strictly increasing sequences of integers with $0 \le d_0$ and $0 \le d'_0$. If $d \le d'$, then $0 \le \tau_2\left(\delta^d_{2,1},\delta^d_{2,2}\right) \le \tau_2\left(\delta^{d'}_{2,1},\delta^{d'}_{2,2}\right)$, where $d \le d'$ means that $d_j \le d'_j$ holds for all $j = 0,\ldots,p$.
\end*{claim*}

We have $\tau_2\left(\delta^d_{2,1},\delta^d_{2,2}\right) =\left(\delta^d_{2,1}\right)^2+\delta^d_{2,2}$. For the minimal sequence of non-negative integers $(0,1,\ldots,p)$, we have $\delta_{2,n} = -(p+1)^n$, and hence
\[
	\tau_2(\delta_{2,1},\delta_{2,2}) = \{-(p+1)\}^2 - (p+1)^2 = 0.
\]

For simplicity, for a strictly increasing sequence $d=(d_0,\ldots,d_p)$, we denote $\tau_2\left(\delta^d_{2,1},\delta^d_{2,2}\right)$ by $\tau_2(d)=\tau_2(d_0,\ldots,d_p)$. To prove the claim, it suffices to show that if we increase any single entry $d_k$ by $1$ (provided that the sequence remains strictly increasing), the value of $\tau_2$ does not decrease. 

To this end, let $\Delta_k = \tau_2(\ldots,d_k+1,\ldots)-\tau_2(\ldots,d_k,\ldots)$. Since $\delta^d_{2,n} = \sum_{j=0}^p d_j^n - \sum_{j=0}^{p+1} j^n$, setting $S=\sum_{j=0}^pd_j$ and $C=\sum_{j=0}^{p+1}j$, we obtain
\begin{align*}
	\Delta_k & = (S+1-C)^2+\left(\sum_{\substack{j=0 \\ j\neq k}}^pd_j^2+\left(d_k+1\right)^2-\sum_{j=0}^{p+1}j^2\right) - (S-C)^2-\left(\sum_{j=0}^pd_j^2-\sum_{j=0}^{p+1}j^2\right) \\
	& = (2S-2C+1)+(2d_k+1) = 2(S+d_k-C+1).
\end{align*}
That is, $\Delta_k < 0$ if and only if $S+d_k < C-1$. Therefore, it suffices to evaluate the minimum value of $S+d_k$.

Noting that $(\ldots,d_k+1,\ldots)$ must be a strictly increasing sequence, the minimum of $S+d_k$ is attained when
\[
	d_j = \begin{cases} j & \text{if } j \le k, \\ j+1 & \text{if } j > k. \end{cases}
\]
Calculating $S+d_k$ in this case yields
\[
	S+d_k = \sum_{j=0}^k j+\sum_{j=k+1}^p(j+1)+k = \sum_{j=0}^p j+(p-k)+k = C-(p+1)+p = C-1.
\]
This implies that $S+d_k \ge C-1$ always holds. From the above, we have $\Delta_k \ge 0$ for any $k$. Consequently, if strictly increasing sequences $d, d'$ satisfy $d \le d'$, then $\tau_2(d) \le \tau_2(d')$, which completes the proof of the claim.

By the claim, for each $k = 0, \ldots, p$, the strictly increasing sequence $d = (d_0, \ldots, d_p)$ that minimizes $S + d_k$ is given by
\[
	d_j = \begin{cases} j & \text{if } j \le k, \\ j+1 & \text{if } j > k. \end{cases}
\]
This sequence satisfies $\tau_2(\ldots, d_k+1, \ldots) = \tau_2(\ldots, d_k, \ldots)$. Moreover, these are the unique strictly increasing sequences such that $d \neq d'$ and $\tau_2(d) = \tau_2(d')$. Setting $k = p$ yields $d = (0, \ldots, p)$, which implies $\tau_2(0, 1, \ldots, p) = 0$. Consequently, we conclude that
\[
	\tau_2(0, \ldots, p) = \tau_2(0, \ldots, p-1, p+1) = \cdots = \tau_2(0, 2, \ldots, p+1) = \tau_2(1, 2, \ldots, p+1) = 0.
\]
\end{proof}

\begin{ex}
The following are examples where $e_1(M)=0$ or $e_2(M)=0$.

The minimal free resolution of the residue field $K$ as an $R$-module is given by the Koszul complex $K_{\bullet}(x_1,\ldots,x_n)$:
\[
	0 \to R(-n)^{\binom{n}{n}} \to \cdots \to R(-2)^{\binom{n}{2}} \to R(-1)^{\binom{n}{1}} \to R \to K \to 0.
\]
That is, $K$ has a pure resolution of type $(0,1,\ldots,n)$. Furthermore, the minimal free resolution of $K(-1)$ is obtained by shifting that of $K$ by $-1$:
\[
	0 \to R(-n-1) \to \dots \to R(-3)^{\binom{n}{2}} \to R(-2)^n \to R(-1) \to K(-1) \to 0.
\]
Hence, $K(-1)$ has a pure resolution of type $(1,2,\ldots,n+1)$. As can also be seen from Proposition~\ref{e_2}, we have $e_1(K) = 0$ and $e_2(K(-1))= 0$.

Next, letting $\mathfrak{m} = (x_1,\ldots,x_n)$ be the maximal ideal, the Betti numbers of $\mathfrak{m}^2$ satisfy $\beta_{ij} = 0$ for $j-i\neq 2$ \cite{EK}. In other words, $R/\mathfrak{m}^2$ has the following minimal free resolution:
\[
	0 \to R(-n-1)^{\beta_n}\to \cdots \to R(-3)^{\beta_2}\to R(-2)^{\beta_1} \to R \to R/\mathfrak{m}^2 \to 0.
\]
This is a pure resolution of type $(0,2,3,\ldots,n+1)$, which implies $e_2\left(R/\mathfrak{m}^2\right) = 0$.
\end{ex}

The pure resolutions provided in the examples above are generally referred to as $m$-linear resolutions. If $M$ admits an $m$-linear resolution as defined below, the computation via Theorem~\ref{thmA} becomes quite involved; hence, we attempt to determine its Hilbert coefficients through an alternative approach.

\begin{dfn}
Let $M$ be a Cohen--Macaulay $R$-module. If $M$ has a pure resolution of type $(0,m, m+1, \dots ,m+p-1)$ for some positive integer $m$, we say that $M$ has an $m$-{\it linear resolution}.
\end{dfn}

\begin{thm}\label{thmB}
Let $M$ be a Cohen--Macaulay $R$-module having an $m$-linear resolution. Then the following holds for any non-negative integer $i$:
 \[
 	e_i(M) = \begin{cases} \beta_0\dbinom{m+p-1}{p+i}\dbinom{p+i-1}{p-1} & \text{if } i < m \\ \\ 0 & \text{if } i \geq m \end{cases}
\]
\end{thm}
\begin{proof}
As mentioned in section, $e_i(M) = (-1)^p\sum_{j=1}^p(-1)^j\beta_j \binom{d_j}{p+i}$ since $d_0 = 0$. Furthermore, according to Theorem \ref{HK}, $\beta_j$ is given by:
\[
	\beta_j = (-1)^{j+1}\beta_0\prod_{\substack{k\neq 0 \\ k \neq j}} \frac{(m+k-1)}{(k-j)}
\]
By combining these, we obtain $e_i(M)$.
\begin{align*}
	e_i(M) & = (-1)^p\beta_0\sum_{j=1}^p(-1)^{2j+1} \prod_{k \neq j}\frac{(m+k-1)}{(k-j)} \cdot \frac{(m+j-1) \cdots (m+j-p-i)}{(p+i)!} \\
	& = \frac{(-1)^{p+1}\beta_0}{(p+i)!} \prod_{k=1}^{p}(m+k-1) \sum_{j=1}^{p}  \frac{\prod_{k=1}^{p+i-1}(m+j-1-k)}{\prod_{k \neq j}(k-j)}.
\end{align*}
Consequently, when $m \leq i$, we have $\prod_{k=1}^{p+i-1}(m+j-1-k) = 0$ because $m+j-p-i \leq 0$, and thus we obtain $e_i(M) =0$.

In the following, assume $m>i$. Setting
\[
	G_j(m) = \prod_{k=1}^{p+i-1}(m+j-1-k)/\prod_{k \neq j}(k-j),
\]
we have
\begin{align*}
	G_j(m) &= \frac{(m+j-2) \cdots m}{(1-j) \cdots (-1)} \cdot  (m-1) \cdots (m-i) \cdot \frac{(m-i-1) \cdots (m+j-p-i)}{1 \cdots (p-j)} \\
	& = (m-1) \cdots (m-i) \cdot (-1)^{j-1} \binom{m+j-2}{j-1}\binom{m-i-1}{p-j},
\end{align*}
which yields
\[
	e_i(M) = (-1)^{p+1}\beta_0\binom{m+p-1}{p+i} \sum_{j=1}^{p}(-1)^{j-1}\binom{m+j-2}{j-1} \binom{m-i-1}{p-j}.
\]
Here, we set
\[
	F_j(m) = (-1)^{j-1}\binom{m+j-2}{j-1} \binom{m-i-1}{p-j},
\]
so that $e_i(M) = (-1)^{p+1}\beta_0\binom{m+p-1}{p+i}\sum_{j=1}^{p}F_{j}(m)$. Next, we show by induction on $\ell$ that
\[
	\sum_{j=1}^\ell(F_j(m+1)-F_j(m)) = (-1)^{\ell-1}\binom{m+\ell-1}{\ell-1}\binom{m-i-1}{p-\ell-1}
\]
holds for $\ell = 1,\ldots,p-1$. When $\ell = 1$, we have
\[
	F_1(m+1)-F_1(m) = \binom{m-i}{p-1}-\binom{m-i-1}{p-1} = \binom{m-i-1}{p-2},
\]
and thus the claim holds. Assume $\ell>1$ and that the claim is true up to $\ell-1$. Then
\begin{align*}
& \sum_{j=1}^{\ell}(F_j(m+1)-F_j(m)) \\
& = F_{\ell}(m+1) - F_{\ell}(m) + \sum_{j=1}^{\ell-1}(F_j(m+1)-F_j(m)) \\
	& = (-1)^{\ell-1} \left[\binom{m+\ell-1}{\ell-1}\binom{m-i}{p-\ell}-\binom{m+\ell-2}{\ell-1}\binom{m-i-1}{p-\ell}-\binom{m+\ell-2}{\ell-2}\binom{m-i-1}{p-\ell} \right] \\
	& = (-1)^{\ell-1} \left[\binom{m+\ell-1}{\ell-1}\binom{m-i}{p-\ell} - \binom{m+\ell-1}{\ell-1}\binom{m-i-1}{p-\ell} \right] \\
	& = (-1)^{\ell-1}\binom{m+\ell-1}{\ell-1}\binom{m-i-1}{p-\ell-1},
\end{align*}
which shows that the claim holds for $\ell =1,\ldots,p-1$. In particular,
\begin{align*}
	\sum_{j=1}^p(F_j(m+1)-F_j(m)) & = F_p(m+1)-F_p(m) + \sum_{j=1}^{p-1}(F_j(m+1)-F_j(m)) \\
	& = (-1)^{p-1}\left[\binom{m+p-1}{p-1}-\binom{m+p-2}{p-1}-\binom{m+p-2}{p-2}\right] \\
	& = (-1)^{p-1}\left[\binom{m+p-2}{p-2}-\binom{m+p-2}{p-2}\right] = 0.
\end{align*}
It follows that $\sum_{j=1}^{p}F_{j}(m)$ is constant independent of $m$. Then, setting $m = i+1$ yields 
\[
	F_k(i+1) = \begin{cases} (-1)^{p-1}\dbinom{p+i-1}{p-1} & \text{if } k=p \\ 0 & \text{if } k \neq p \end{cases},
\]
so $\sum_{j=1}^{p}F_j(m) = (-1)^{p-1}\binom{p+i-1}{p-1}$ holds. From the above, we obtain the following:
\[
	e_i(M) = (-1)^{p+1}\beta_0\binom{m+p-1}{p+i} (-1)^{p-1}\binom{p+i-1}{p-1} = \beta_0\binom{m+p-1}{p+i}\binom{p+i-1}{p-1}.
\]
\end{proof}

Theorem \ref{thmB} applies to the example in \cite[Example 2.8 (4)]{N}.

\begin{ex}
Let $I$ be the ideal of $R$ generated by the maximal minors of an $m\times(m+1)$ matrix whose entries are all linear forms of $R$. Moreover, we assume $\grade I = 2$. Then, by Burch's theorem, $R/I$ has a graded $R$-free resolution of the following form:
\[
	0\to R(-(m+1))^{\oplus m}\to R(-m)^{\oplus(m+1)}\to R \to R/I\to 0.
\]
That is, $R/I$ has an $m$-linear resolution. Noting that $\beta_0 = 1$ and $p = 2$, it follows from Theorem \ref{thmB} that
\[
	e_i(R/I) = (i+1)\binom{m+1}{i+2}
\]
holds for any non-negative integer $i$.
\end{ex}

\section{Application to Boij--S\"{o}derberg Theory}
\begin{dfn}\label{dfn4}
For any strictly increasing sequences of integers $\underline{d} = (\underline{d}_0,\ldots,\underline{d}_p)$ and $\overline{d} = (\overline{d}_0,\ldots,\overline{d}_p)$, let $V_{\underline{d},\overline{d}}$ be the vector space over the rational numbers spanned by all matrices $\left(\beta_{ij}\right)$ such that:
\begin{enumerate}
	\item $\beta_{ij}$ is a solution to the system of linear equations $(\ast)$ in Section 2.
	\item $\beta_{ij} = 0$ whenever $j < \underline{d}_i$ or $j > \overline{d}_i$ (or $i < 0$ or $i > p$).
\end{enumerate}
An element $D = (\beta_{ij})$ of $V_{\underline{d},\overline{d}}$ is called a {\it diagram}. Analogously to the case of $R$-modules, we define the S-polynomial, $h$-vector,  and Hilbert coefficients of $D$ as follows:
\[
S_D(t) = \sum_{i,j}(-1)^i \beta_{ij} t^j, \quad Q_D(t) = \frac{S_D(t)}{(1-t)^p}, \quad \text{and}\quad e_i(D) = \frac{Q_D^{(i)}(1)}{i!}.
\]
Furthermore, we define the codimension of $D$ to be $p$.

In this setting, as in the case of modules, $S_D(t)$ satisfies $S_D^{(i)}(1) = 0$ for $i = 0,\ldots,p-1$ and $S_D^{(p+i)}(1) = (-1)^p(p+i)!e_i(D)$ for any non-negative integer $i$.

\end{dfn}

Let $M$ be a Cohen--Macaulay $R$-module of codimension $p$. The {\it maximal and minimal shifts} of degree $i$ of $M$ are defined by
\[
	\overline{d}_i(M) = \max\{ \, j \mid\, \beta_{ij}(M) \neq 0 \}  \text{ and } \underline{d}_i(M) = \min\{ \, j \mid\, \beta_{ij}(M) \neq 0 \},
\]
respectively. It is well known that when $M$ is Cohen--Macaulay, the sequences
\[
	\overline{d}(M) = \left(\overline{d}_0(M),\overline{d}_1(M),\ldots,\overline{d}_p(M)\right) \, \text{ and } \, \underline{d}(M) = \left(\underline{d}_0(M),\underline{d}_1(M),\ldots,\underline{d}_p(M)\right)
\]
are strictly increasing. Using the notation introduced in Definition \ref{dfn4} we find that the Betti diagram of $M$, $\beta(M)$, is an element in the vector space $V_{\underline{d}(M),\overline{d}(M)}$. Let $\underline{d}$ and $\overline{d}$ be two strictly increasing sequences of integers and denote by $B_{\underline{d},\overline{d}}$ the set of Betti diagrams in $V_{\underline{d},\overline{d}}$. That is, a diagram $D$ belongs to $B_{\underline{d},\overline{d}}$ if there exists a module $M$ such that $D = \beta(M)$. Furthermore, in this case, it follows immediately from the definitions that the Hilbert coefficients $e_i\left(\beta(M)\right)$ coincide with the Hilbert coefficients of the module $M$.

\begin{dfn}
For any strictly increasing sequence of integers $d = (d_0,d_1,\ldots,d_p)$, the matrix $\pi(d)$ defined by
\[
	\pi(d)_{ij} = \begin{cases} (-1)^{i+1}\dfrac{\prod_{k=1}^p\left(d_k-d_0\right)}{\prod_{\substack{k=0 \\ k\neq i}}^p(d_k-d_i)} & \text{if } j =d_i, \\ 0 & \text{if } j\neq d_i,\end{cases}
\]
is called a {\it pure diagram}. Naturally, if $i=0$, we have $\sum_j\pi(d)_{0j}=\pi(d)_{0d_0} = 1$, and for $i\neq 0$, $\pi(d)_{ij}$ can be rewritten as follows:
\[
	\pi(d)_{ij} = \begin{cases} (-1)^{i+1}\displaystyle \prod_{\substack{k=1 \\ k\neq i}}^p\dfrac{d_k-d_0}{d_k-d_i} & \text{if } j =d_i, \\ 0 & \text{if } j\neq d_i,\end{cases}
\]
Let the partial order $d \le d'$ for integer sequences of length $p+1$ be defined by $d_i \le d'_i$ for all $i = 0, \dots, p$. Then, for any two strictly increasing sequences $\underline{d}$ and $\overline{d}$ of length $p+1$, the condition $\underline{d} \le d \le \overline{d}$ implies that $\pi(d) \in V_{\underline{d}, \overline{d}}$.
\end{dfn}

As seen in Theorem \ref{HK}, if a Cohen--Macaulay module $M$ has a pure resolution of type $d=(d_0, \ldots, d_p)$, then its Betti diagram $\beta(M)_{ij}$ is given by
\[
\beta(M)_{ij} = \begin{cases} (-1)^{i+1}\beta_0 \displaystyle \prod_{\substack{k=1 \\ k \neq i}}^p \dfrac{d_k-d_0}{d_k-d_i} & \text{if } j = d_i, \\ 0 & \text{if } j \neq d_i. \end{cases}
\]
In other words, the pure diagram $\pi(d)$ for a strictly increasing sequence $d = (d_0,\ldots,d_p)$ originates from the Betti diagram of a Cohen--Macaulay module $M$ that has a pure resolution of type $d = (d_0,\ldots,d_p)$ and satisfies $\beta_0 = 1$.

As discussed in Section 3, the Hilbert coefficients of a Cohen--Macaulay module with a pure resolution are expressed in the form shown in Theorem \ref{thmA}. Consequently, the same holds for the Hilbert coefficients of a pure diagram. That is, they are given by
\[
	e_i(\pi(d)) = \frac{\prod_{j=1}^p(d_j-d_0)}{(p+i)!i!} \cdot \tau_i(\delta_{i,1}, \dots, \delta_{i,i}),
\]
where $\delta_{i,n} = \sum_{j=0}^pd_j^n-\sum_{j=0}^{p+i-1}j^n$, as defined in Section 3.

\begin{lem}
If $d \le d'$ and $d_0 = d'_0 \ge 0$, then $e_i(\pi(d)) \le e_i(\pi(d'))$ for $i=0,1,2$.
\end{lem}

\begin{proof}
Since $\tau_0 = 1$, it follows that $e_0(\pi(d)) = \frac{\prod_{j=1}^{p}(d_j-d_0)}{p!}$. Consequently, if $d_0 = d'_0$, the inequality
\[
	e_0(\pi(d)) = \frac{\prod_{j=1}^p(d_j-d_0)}{p!} \le \frac{\prod_{j=1}^p(d'_j-d'_0)}{p!} = e_0(\pi(d'))
\]
immediately holds for the strictly increasing sequences satisfying $d \le d'$.

Next, we consider $e_1(\pi(d)) = \frac{\prod_{j=1}^p(d_j-d_0)}{(p+1)!}\tau_1(\delta_{1,1})$. Since $\tau_1(\delta_{1,1}) = \delta_{1,1} = \sum_{j=0}^p(d_j-j)\ge 0$, the order of strictly increasing sequences is preserved; that is, if $d \le d'$, then $\tau_1\left(\delta_{1,1}^d\right) \le \tau_1\left(\delta_{1,1}^{d'}\right)$, where $\delta_{1,1}^d$ denotes the value determined for the sequence $d = (d_0, \dots, d_p)$ as in Definition \ref{delta}. Similarly to the case of $e_0(\pi(d))$, for pure diagrams satisfying $d_0 = d'_0$ and $d \le d'$, we have $\prod_{j=1}^p (d_j-d_0) \le \prod_{j=1}^p(d'_j-d'_0)$. Combining this with the fact that $\tau_1\left(\delta_{1,1}^d\right) \le \tau_1\left(\delta_{1,1}^{d'}\right)$, we conclude that $e_1(\pi(d)) \le e_1(\pi(d'))$ holds.

Regarding $e_2$, it is also sufficient to compare $\tau_2\left(\delta_{2,1}^d, \delta_{2,2}^d\right)$ and $\tau_2\left(\delta_{2,1}^{d'}, \delta_{2,2}^{d'}\right)$. As shown in the Claim within Proposition \ref{e_2}, the order of strictly increasing sequences is preserved under $\tau_2$. Since $\tau_2\left(\delta_{2,1}^d, \delta_{2,2}^d\right) \ge 0$ holds for any $d$, it follows that $e_2(\pi(d)) \le e_2(\pi(d'))$ holds for any strictly increasing sequences $d$ and $d'$ satisfying $d_0 = d'_0$ and $d \le d'$.
\end{proof}

If $D \in V_{\underline{d},\overline{d}}$ is a linear combination of pure diagrams over the rational numbers, say $D = \sum c_k\pi(d^{(k)})$ for some strictly increasing sequences $d^{(k)}$, then we have
\begin{eqnarray*}
	S_D(t) & = & \sum_j\left(\sum_i(-1)^i\sum_kc_k\pi\left(d^{(k)}\right)_{ij}\right)t^j \\
	& = & \sum_kc_k\left(\sum_{i,j}(-1)^i\pi\left(d^{(k)}\right)_{ij}t^j\right) = \sum_kc_kS_{\pi\left(d^{(k)}\right)}(t).
\end{eqnarray*}
As mentioned above, $S_D^{(p+i)}(1) = (-1)^p(p+i)!e_i(D)$ holds for any non-negative integer $i$, as in the case of modules. Therefore, $e_i(D)$ can be expressed as
\[
	e_i(D) = (-1)^p\frac{1}{(p+i)!} S_D^{(p+i)}(1) = (-1)^p\frac{1}{(p+i)!}\sum c_k S_{\pi(d^{(k)})}^{(p+i)}(1) = \sum c_ke_i(\pi(d^{(k)})).
\]
That is to say, if $D \in V_{\underline{d},\overline{d}}$ is expressed as a linear combination of pure diagrams, then the same linearity holds for the S-polynomial and the Hilbert coefficients of $D$.

Next, we introduce the results conjectured by Boij and S\"{o}derberg \cite{BS} and subsequently proven by Eisenbud and Schreyer \cite[Theorem 0.2]{ES}.

\begin{thm}[Eisenbud--Schreyer]\label{ES}
Let $M$ be a Cohen--Macaulay $R$-module of codimension $p$, and let $\beta(M) = (\beta_{ij})$ be the Betti diagram of $M$. Then there exist non-negative rational numbers $c_k$ and pure diagrams $\pi(d^{(k)})$ such that
\[
	\beta(M) = \sum_{\underline{d}(M)\le d^{(k)} \le \overline{d}(M)}c_k\pi\left(d^{(k)}\right).
\]
In particular, $\beta(M)$ is a non-negative rational linear combination of pure diagrams.
\end{thm}

In the theorem above, the coefficients $c_k$ satisfy $\sum_k c_k = \mu(M)$, where $\mu(M)$ denotes the number of minimal generators of $M$. This can be seen as follows: by definition, we have $\mu(M) = \sum_j\beta_{0j}$, and the theorem implies $\sum_j\beta_{0j}=\sum_k c_k\sum_j \pi\left(d^{(k)}\right)_{0j}$. Since each $\pi(d^{(k)})$ is a pure diagram, its components satisfy $\sum_j\pi(d^{(k)})_{0j} = 1$ for all $k$. Combining these yields $\sum_k c_k = \mu(M)$. As noted in \cite{BS}, the Multiplicity Conjecture of Huneke and Srinivasan \cite{HS} follows as a consequence of Theorem~\ref{ES}.

\begin{cor}
If $M = R/I$ is a Cohen--Macaulay $R$-module of codimension $p$, then
\[
	\frac{\prod_{k=1}^p \underline{d}_k(M)}{p!} \le e_0(M) \le \frac{\prod_{k=1}^p \overline{d}_k(M)}{p!}.
\] 
\end{cor}

Application of Theorem \ref{ES} yields the following inequality concerning the first and second Hilbert coefficients.

\begin{thm}\label{e_i_bounds}
Let $M$ be a Cohen--Macaulay $R$-module of codimension $p$ and $\mu(M)$ denote the number of minimal generators of $M$. If $\underline{d}_0(M) = \overline{d}_0(M) \ge 0$, then the following inequalities hold:
\begin{align*}
	\frac{\prod_{k=1}^p(\underline{d}_k(M)-\underline{d}_0(M))}{(p+1)!}\sum_{j=0}^p\left(\underline{d}_j(M)-j\right) \le \frac{e_1(M)}{\mu(M)} \le \frac{\prod_{k=1}^p(\overline{d}_k(M)-\overline{d}_0(M))}{(p+1)!}\sum_{j=0}^p\left(\overline{d}_j(M)-j\right), \\
	\frac{\prod_{k=1}^p(\underline{d}_k(M)-\underline{d}_0(M))}{(p+2)! 2!}\tau_2\left(\delta^{\underline{d}(M)}_{2,1},\delta^{\underline{d}(M)}_{2,2}\right) \le \frac{e_2(M)}{\mu(M)} \le \frac{\prod_{k=1}^p(\overline{d}_k(M)-\overline{d}_0(M))}{(p+2)! 2!}\tau_2\left(\delta^{\overline{d}(M)}_{2,1},\delta^{\overline{d}(M)}_{2,2}\right).
\end{align*}
\end{thm}

\begin{proof}
For convenience, we simply write $\underline{d}$ and $\overline{d}$ for $\underline{d}(M)$ and $\overline{d}(M)$, respectively. By Theorem \ref{ES}, the Betti diagram $\beta(M)$ of $M$ can be expressed as
\[
	\beta(M) = \sum_{\underline{d} \le d^{(k)} \le \overline{d}} c_k \pi\left(d^{(k)}\right),
\]
where each $c_k$ is a non-negative rational number satisfying $\sum c_k = \mu(M)$, and each $\pi(d^{(k)})$ is a pure diagram. If $\underline{d}_0 = \overline{d}_0 \ge 0$, then as previously noted, the inequalities $e_i(\pi(\underline{d})) \le e_i(\pi(d^{(k)})) \le e_i(\pi(\overline{d}))$ hold for each $k$ and for $i =1,2$. Since $c_k \ge 0$ for all $k$, it follows that
\[
	\sum c_k e_i(\pi(\underline{d})) \le \sum c_k e_i(\pi(d^{(k)})) \le \sum c_k e_i(\pi(\overline{d}))
\]
 for $i = 1,2$. Here, the middle terms coincide with $e_i(\beta(M)) = e_i(M)$ for $i = 1,2$. Furthermore, since $\sum c_k = \mu(M)$, the left- and right-hand sides reduce to $\mu(M)e_i(\pi(\underline{d}))$ and $\mu(M)e_i(\pi(\overline{d}))$, respectively.
\begin{align*}
	e_1(\pi(\underline{d})) & = \frac{\prod_{k=1}^p (\underline{d}_k - \underline{d}_0)}{(p+1)!} \sum_{j=0}^p (\underline{d}_j - j), & e_1(\pi(\overline{d})) & = \frac{\prod_{k=1}^p (\overline{d}_k - \overline{d}_0)}{(p+1)!} \sum_{j=0}^p (\overline{d}_j - j), \\
	e_2(\pi(\underline{d})) & = \frac{\prod_{k=1}^p (\underline{d}_k - \underline{d}_0)}{(p+2)! 2!} \tau_2\left(\delta^{\underline{d}}_{2,1},\delta^{\underline{d}}_{2,2}\right), & e_2(\pi(\overline{d})) & = \frac{\prod_{k=1}^p (\overline{d}_k - \overline{d}_0)}{(p+2)! 2!} \tau_2\left(\delta^{\overline{d}}_{2,1},\delta^{\overline{d}}_{2,2}\right).
\end{align*}
From these expressions, the assertion now follows.
\end{proof}

\end{document}